\documentclass[11pt,a4paper,reqno]{amsart}
\usepackage[width=146mm,height=231mm,centering,headsep=6mm,headheight=14pt]{geometry}
\usepackage{amsmath,amssymb,mathtools}
\usepackage{microtype,needspace}
\usepackage[hidelinks,bookmarksnumbered]{hyperref}
\hypersetup{
  pdftitle={Counterexamples to Berger's conjecture and its Artinian analogue},
  pdfsubject={Commutative algebra and differentials of algebraic curves},
  pdfkeywords={Berger's conjecture, curve singularities, Kahler differentials, Artinian algebras}}
\allowdisplaybreaks[1]
\numberwithin{equation}{section}
\newtheorem{theorem}{Theorem}[section]
\newtheorem{lemma}[theorem]{Lemma}
\newtheorem{proposition}[theorem]{Proposition}
\newtheorem{corollary}[theorem]{Corollary}
\theoremstyle{definition}
\newtheorem{example}[theorem]{Example}
\theoremstyle{remark}
\newtheorem*{remark}{Remark}
\newcommand{\Om}[1]{\Omega^1_{#1/k}}
\newcommand{\dd}{\mathrm{d}}
\newcommand{\m}{\mathfrak m}
\newcommand{\n}{\mathfrak n}
\newcommand{\F}{\mathbb F_2}
\newcommand{\trp}{^{\mathsf T}}
\newcommand{\ee}{\mathbf e}
\newcommand{\Span}{\operatorname{span}_k}
\newcommand{\gr}{\operatorname{gr}}
\newcommand{\rank}{\operatorname{rank}}
\newcommand{\coker}{\operatorname{coker}}
\newcommand{\hc}[1]{H(#1)}
\newcommand{\doiarticle}[2]{\href{https://doi.org/#1}{#2}}

\title[Berger's conjecture and its Artinian analogue]
{Counterexamples to Berger's conjecture\\
and its Artinian analogue}
\author[Yubin Gao]{Yubin Gao}
\address{School of Mathematics and statistics, Shaanxi Normal University}
\email{gaoyb@snnu.edu.cn}
\date{}

\begin{document}
\lefthyphenmin=3
\righthyphenmin=3

\begin{abstract}
Over every field of characteristic zero we disprove Berger's conjecture
for reduced affine curves by constructing a singular integral affine
curve with torsion-free K\"ahler differentials. The normalization is
the affine line, and the unique singular point has several smooth
branches. The conjecture also fails for one-dimensional local domains
essentially of finite type and for reduced complete local rings.
In the latter case we prove that the universally finite module of
differentials is torsion-free.
We first construct a counterexample to the Artinian Berger conjecture
of Corti\~nas, Geller and Weibel inside a finite product of copies
of $k[t]/(t^{32})$. We then prove that the induced maps on
differentials remain injective at all truncation orders $N\ge 32$.
\end{abstract}
\maketitle

\section{Introduction}

Let $k$ be a field of characteristic zero and put $\Omega_R=\Om R$.
Does every singular point of an algebraic curve contribute a nonzero
torsion differential? In 1963 Berger \cite{Berger} proposed the
following conjecture \cite{Report,CGW}.

\medskip
\noindent\textbf{Berger's conjecture.}\enspace
\emph{Let $R$ be the coordinate ring of a reduced affine curve over $k$.
Then $\Omega_R$ is torsion-free if and only if $R$ is regular.}
\medskip

At a regular point the module of differentials is free of rank one.
For the converse, let $S$ be the normalization of $R$. Since
$\Omega_S$ is torsion-free and $R$ and $S$ have the same total
ring of fractions, $\ker(\Omega_R\to\Omega_S)$ is the torsion of
$\Omega_R$. Thus Berger's conjecture predicts that at a singular
point some nonzero differential vanishes on every branch.

Berger \cite{Berger} proved the conjecture for integral curves of
deviation at most one and Ulrich \cite{Ulrich} for reduced curves
of deviation at most three. For graded curves and smoothable complex curve
singularities see \cite{Scheja} and \cite{Bassein}, respectively.
Our main result gives a counterexample even for an integral curve.
Localization at its singular point and completion give counterexamples
for local domains essentially of finite type and for reduced complete
local rings, respectively (Corollary~\ref{versions}). In the complete
case we use the universally finite module of differentials. Put
\begin{equation}\label{parameters}
  r=32,\qquad e=1+(2^r-1)^2,\qquad
  \beta=\binom{e}{2},\qquad s=2^{r(r+1)/2}\beta .
\end{equation}

\begin{theorem}\label{curve}
There is a one-dimensional affine $k$-domain $R$ with normalization
$k[z]$ such that $\Omega_R$ is torsion-free and $\operatorname{Spec}R$
has a unique singular point $\n$. This point is $k$-rational, of
embedding dimension $e$ and multiplicity $s$. The conductor is
$\n^r$, and the completion of $R_\n$ is reduced with $s$ smooth branches.
\end{theorem}

\Needspace{10\baselineskip}
\begin{corollary}\label{versions}
Over any field $k$ of characteristic zero, Berger's conjecture fails
in the following classes.
\begin{enumerate}
  \setlength{\itemsep}{1pt}\setlength{\parskip}{0pt}\setlength{\parsep}{0pt}
  \item[\textup{(i)}] Integral affine curves over $k$.
  \item[\textup{(ii)}] One-dimensional local domains essentially of finite type over $k$.
  \item[\textup{(iii)}] One-dimensional reduced complete local $k$-algebras,
  with the universally finite module of differentials.
\end{enumerate}
In \textup{(iii)} one may take all branches to be smooth.
\end{corollary}
\begin{proof}
Theorem~\ref{curve} gives (i). For (ii), let $T=R_\n$ and $\m=\n T$.
Then $T$ is a singular one-dimensional local domain essentially of
finite type over $k$. By localization $\Omega_T\simeq(\Omega_R)_\n$
is torsion-free. It has rank one since $\operatorname{Frac}T=k(z)$,
whereas $\Omega_T\otimes_T k\simeq\m/\m^2$ has dimension $e>1$,
so $\Omega_T$ is not free.

For (iii), put $C=\widehat T$. Completion preserves dimension and
embedding dimension, so $C$ is one-dimensional and singular.
By Theorem~\ref{curve} it is reduced with $s$ smooth branches.
We claim that its universally finite module of differentials satisfies
\[
  \Omega^{\mathrm{uf}}_{C/k}\simeq C\otimes_T\Omega_T .
\]
To see this, let $M$ be a finite $C$-module and consider the restriction map
\[
  \operatorname{Der}_k(C,M)\longrightarrow\operatorname{Der}_k(T,M).
\]
By the Leibniz rule, a derivation on either ring sends the $(q+1)$st
power of its maximal ideal into $\m^qM$ for every $q\ge0$.
Thus all these derivations are continuous. Since $M$ is complete and
separated, each derivation on $T$ extends uniquely to $C$, and the
Leibniz rule passes to the limit. Restriction is therefore bijective.
By the universal property of $\Omega_T$, the finite $C$-module
$C\otimes_T\Omega_T$ represents $k$-derivations into finite
$C$-modules, proving the claim.

Clearing denominators for a finite set of generators of
$\Omega_T\subseteq k(z)\,\dd z$ gives a $T$-linear embedding
$\Omega_T\hookrightarrow T$. Flatness of $C$ over $T$ now gives
\[
  \Omega^{\mathrm{uf}}_{C/k}\simeq C\otimes_T\Omega_T\hookrightarrow C .
\]
Thus every nonzerodivisor of $C$ acts injectively on
$\Omega^{\mathrm{uf}}_{C/k}$.
\end{proof}

The completion has zero divisors, so our example leaves open the case
of complete local domains. For related results see
\cite{HHMM,HMM,Maitra,MM,Miranda}.

Corti\~nas, Geller and Weibel \cite[Main Theorem 0.1]{CGW} proved
that their Artinian Berger conjecture implies Berger's conjecture.
A \emph{principal ideal algebra} is a finite-dimensional $k$-algebra
in which every ideal is principal. Such algebras are products of
$K[t]/(t^N)$ with $K/k$ finite. For any finite-dimensional $A$ put
$\tau(A)=\bigcap_{\varphi:A\to D}\ker(\Omega_A\to\Omega_D)$, where
$D$ ranges over the principal ideal algebras. The Artinian conjecture
asserts that $\tau(A)=0$ forces $A$ to be a principal ideal algebra
\cite[Proposition 2.4]{CGW}.

For local $(A,\m)$ with $\m^3=0$ this was proved in
\cite[Theorem 2.11]{CGW}. Corti\~nas and Krongold
\cite[Theorem 2.1 and Corollary 3.2]{CK} proved it for standard
graded algebras and graded Gorenstein algebras, crediting
P.~Solern\'o as a coauthor of the first result.

\Needspace{8\baselineskip}
The following counterexample is the starting point of our construction.

\begin{theorem}\label{art}
There is a local $k$-subalgebra $(A,\m)$ of
$B=\prod_{\xi=1}^s k[t]/(t^r)$ with $A/\m=k$,
$\m^r=0$, $\m^{r-1}\ne0$ and $\dim_k\m/\m^2=e$ such that
\[
 \Omega_A\longrightarrow\Omega_B\quad\text{is injective},\qquad
 \dim_k\Omega_A=\dim_k A-1+\beta .
\]
The generators of $A$ can be chosen with rational coefficients.
\end{theorem}

Thus $\tau(A)=0$ although $\m$ is not principal. Our proof of
Theorem~\ref{curve} uses injectivity on differentials at every
truncation of order $N\ge r$. For each such $N$, let $A_N$ be the
inverse image of $A$ in $B_N=\prod_{\xi=1}^s k[t]/(t^N)$.
Lemma~\ref{lift} shows that $\Omega_{A_N}\to\Omega_{B_N}$ is injective.
We realize $A_N\subseteq B_N$ by reducing $R\subseteq k[z]$ modulo
$\n^N$ and apply Krull's intersection theorem at $\n$.

\section{Preliminaries}

Write $\hc A=\Omega_A/\dd A$, where $\dd A$ is taken as a $k$-vector
space. Thus $\hc A=HC_1(A/k)$. We use two observations of
Corti\~nas, Geller and Weibel \cite[Lemma 2.5 and Propositions 2.6, 2.16]{CGW}.
First, $xy=0$ in $A$ implies $x\,\dd y\in\tau(A)$. In each
factor $K[t]/(t^N)$, if both images are nonzero, their orders add
up to at least $N$. Now $\Om K=0$ and $t^{N-1}\dd t=0$. Secondly, if $V$ is a vector
space and $V^2=0$ in $k\oplus V$, then
\begin{equation}\label{square}
 \Omega_{k\oplus V}=\dd V\oplus\bigwedge\nolimits^2 V,\qquad
 v\,\dd w\longleftrightarrow v\wedge w .
\end{equation}
In fact the relations obtained by differentiating $vw=0$ are just
$v\,\dd w+w\,\dd v=0$.

\begin{lemma}\label{integration}
Let $(A,\m)$ be a local subalgebra of
$B=\prod_{\xi\in X}k[t]/(t^{N_\xi})$ with residue field $k$, where
$X$ is finite and nonempty. Put $L=\sqrt{0_B}$, $V=\m/\m^2$,
$e=\dim_k V$ and let $\rho:\Omega_A\to\Omega_B$ be induced by inclusion. Then
\begin{equation}\label{exact}
 0\longrightarrow\ker\rho\longrightarrow\hc A
 \xrightarrow{\ \mathcal I\ } L/\m
 \longrightarrow\coker\rho\longrightarrow0
\end{equation}
is an exact sequence of $k$-vector spaces, where $\mathcal I$ is
induced by integration with zero constant terms.
Moreover $\dim_k\hc A\ge\binom e2$. If $e>0$ and $\rho$ is injective, then
\begin{equation}\label{count}
 1+\binom e2\le\sum_{\xi\in X}\min\{\nu_\xi,N_\xi-1\},
\end{equation}
where $\nu_\xi$ is the least order of the image of $\m$ on the
$\xi$th factor, with $\nu_\xi=N_\xi$ for the zero image.
\end{lemma}
\begin{proof}
The derivation $\dd:L\to\Omega_B$ is an isomorphism of vector spaces
with inverse given by integration. In particular $\rho$ maps $\dd A$
isomorphically onto $\dd\m\subseteq\Omega_B$. Factoring out these
two spaces gives \eqref{exact}. By \eqref{square} the natural map
$\hc A\to H(A/\m^2)=\bigwedge^2 V$ is onto.

Choose $x\in\m\setminus\m^2$ of order $\nu_\xi$ on every nonzero
projection of $\m$. This amounts to avoiding finitely many proper
subspaces of $\m$ over the infinite field $k$. The image of $\bar x$ acting on $\Omega_{k\oplus V}$
is $\bar x\wedge V$, of dimension $e-1$. Hence, if $\rho$ is injective,
\[
 1+\binom e2=\dim_k\frac{\Omega_{k\oplus V}}{\bar x\Omega_{k\oplus V}}
 \le\dim_k\frac{\Omega_A}{x\Omega_A}
 =\dim_k(0:_{\Omega_A}x)\le\dim_k(0:_{\Omega_B}x).
\]
Since $\Omega_B=\prod_\xi(k[t]/(t^{N_\xi-1}))\,\dd t$, the last
dimension is the right hand side of \eqref{count}.
\end{proof}
In particular, when all the $\nu_\xi$ are one and $N_\xi\ge2$,
injectivity requires at least $1+\binom e2$ factors.

Let $C=\gr_\m A$ and choose a basis $(y_a)_{a\in T}$ of $C_1=V$,
where $T$ is totally ordered. Denote by $P=k[Z_a:a\in T]$ the
polynomial algebra and by $\bar F$ the image of $F$ under $Z_a\mapsto y_a$.
Consider the map
\begin{equation}\label{gradient}
 D:P_3\longrightarrow C_2\otimes_k V,\qquad
 F\longmapsto\sum_{a\in T}\overline{\frac{\partial F}{\partial Z_a}}
                       \otimes y_a .
\end{equation}

\begin{lemma}\label{dimension}
Under the assumptions of Lemma~\ref{integration}, suppose that $D$ is
onto. If $x_a$ lifts $y_a$ to $\m$, then the classes of
\[
  \alpha_{ab}=x_a\,\dd x_b-x_b\,\dd x_a,\qquad a<b,
\]
form a basis of $\hc A$. In particular
$\dim_k\Omega_A=\dim_k A-1+\binom e2$.
\end{lemma}
\begin{proof}
Give $\dd y_a$ degree one. The map $C_2\otimes V\to(\Omega_C)_3$
sending $f\otimes y_a$ to $f\,\dd y_a$ is onto. Its composite with
$D$ sends $F$ to $\dd\bar F$. Thus $(\Omega_C)_3=\dd C_3$. Contraction
with the Euler derivation maps $\dd f$ to $3f$ for $f\in C_3$ and
is therefore injective on $(\Omega_C)_3$. It follows that
\begin{equation}\label{swap}
 y_c(y_a\,\dd y_b-y_b\,\dd y_a)=0\qquad(a,b,c\in T).
\end{equation}
For $j\ge3$, \eqref{swap} makes the $j$ terms of
$\dd(y_{a_1}\cdots y_{a_j})$ equal. Hence every form of degree at
least three is exact. In degree two we use
$2y_a\,\dd y_b=\dd(y_ay_b)+y_a\,\dd y_b-y_b\,\dd y_a$.
Consequently $\dim_k\Omega_C\le\dim_k C-1+\binom e2$.

Put $F^j\Omega_A=\m^{j-1}\Omega_A$ for $j\ge1$. Since
$\dd(\m^j)\subseteq F^j\Omega_A$, the rule $[f]\mapsto[\dd f]$
on $\m^j/\m^{j+1}$ for $j\ge1$, extended by zero on $C_0=k$,
defines a derivation $C\to\gr_F\Omega_A$. The induced map
$\Omega_C\to\gr_F\Omega_A$ is surjective since the initial forms of
the $\dd x_a$ generate $\gr_F\Omega_A$. The same upper bound holds for
$\Omega_A$. As $\dim_k\dd A=\dim_k A-1$, Lemma~\ref{integration}
gives equality. The images of the $\alpha_{ab}$ in \eqref{square}
are $2y_a\wedge y_b$, proving the assertion.
\end{proof}
Let $E=k^X$ with componentwise multiplication and let $B_N=E[t]/(t^N)$.
For $p=(p_a)_{a\in T},q=(q_a)_{a\in T}$ in $E^T$, write
$p(\xi)=(p_a(\xi))_{a\in T}$ and
$q(\xi)=(q_a(\xi))_{a\in T}$, as column vectors. Set
\begin{equation}\label{W}
 W_j=\Span\{p_{a_1}\cdots p_{a_j}:a_i\in T\},\qquad
 W_0=k\mathbf1,\qquad C_N=\bigoplus_{j=0}^{N-1}W_jt^j\subset B_N .
\end{equation}

\begin{proposition}\label{criterion}
Let $r\ge4$, let the $p_a$ be linearly independent and suppose that
\begin{equation}\label{symmetric}
 p_aq_b+p_bq_a\in W_{r-1}\qquad(a,b\in T).
\end{equation}
Set $x_a=p_at+q_at^{r-2}$ and $A=k[x_a:a\in T]\subseteq B_r$.
Then $\gr_\m A=C_r$ for $\m=(x_a:a\in T)$. If \eqref{gradient}
is onto for $C_r$, then
\[
 \dim_k\ker(\Omega_A\to\Omega_{B_r})=\binom{|T|}{2}-\rank\Theta,
\]
where, for $y_a=p_at$,
\begin{equation}\label{theta}
 \Theta:\bigwedge\nolimits^2(C_r)_1\longrightarrow E/W_{r-1},\qquad
 y_a\wedge y_b\longmapsto p_aq_b-p_bq_a+W_{r-1}.
\end{equation}
\end{proposition}
\begin{proof}
A product of $j\ge3$ generators is $p_{a_1}\cdots p_{a_j}t^j$.
By \eqref{symmetric}, $x_ax_b-p_ap_bt^2$ belongs to
$W_{r-1}t^{r-1}\subseteq\m^{r-1}$. Hence
\begin{equation}\label{pieces}
 A=k\mathbf1\oplus\bigoplus_a kx_a\oplus\bigoplus_{j=2}^{r-1}W_jt^j,
 \qquad \m^i=\bigoplus_{j=i}^{r-1}W_jt^j\quad(i\ge2).
\end{equation}
This proves the assertion on $\gr_\m A$. By Lemma~\ref{dimension}
it suffices to calculate $\mathcal I$ on the $\alpha_{ab}$. We have
\[
 \rho(\alpha_{ab})=(r-3)(p_aq_b-p_bq_a)t^{r-2}\dd t,\qquad
 \mathcal I([\alpha_{ab}])=\frac{r-3}{r-1}(p_aq_b-p_bq_a)t^{r-1}+\m .
\]
Since $\m\cap Et^{r-1}=W_{r-1}t^{r-1}$, the result follows from
\eqref{exact}.
\end{proof}
\begin{example}\label{small}
The condition on the cubics cannot be omitted. Take $r=4$,
$T=\{0,1\}$, $X=\{0,1,2,3,4\}$ and
\[
 p_0=\mathbf1,\quad p_1=(0,1,2,3,4),\quad
 q_0=(1,\tfrac14,0,0,0),\quad q_1=(1,0,0,0,0).
\]
Then $W_3$ is the kernel of the fourth difference
$\lambda=(1,-4,6,-4,1)$, and
\[
  \sum_\xi\lambda(\xi)p(\xi)q(\xi)\trp
     =\begin{pmatrix}0&1\\-1&0\end{pmatrix}.
\]
Thus \eqref{symmetric} holds and $\Theta$ is an isomorphism.
But $D$ maps a space of dimension four into one of dimension six.
By \eqref{pieces}, $\dim_k A=1+2+3+4=10$, so
$A\simeq k[U,V]/(U,V)^4$. The form $x_0\alpha_{01}$ is nonzero
since all differentiated relations have degree at least four.
Its image in $\Omega_{B_4}$ is zero since $t^3\dd t=0$.
\end{example}
\section{The Artinian construction}

Fix $r,e,\beta,s$ as in \eqref{parameters}. Let $G=M_r(\F)$ be the additive group of binary matrices and let
$G^*=\operatorname{Hom}_{\F}(G,\F)$. Put
\[
 T=\{a\in G:\rank a\le1\},\qquad \chi_M(\xi)=(-1)^{\xi(M)}
       \quad(M\in G,\ \xi\in G^*).
\]
Order $T$ with $0$ first. Each nonzero $a\in T$ has a unique
expression $uv\trp$ with $u,v\ne0$, so $|T|=e$. For $X\subseteq G^*$
take $p_a=\chi_a|_X$. Since $\chi_M\chi_N=\chi_{M+N}$ and a matrix
of rank $j$ is a sum of $j$ matrices of rank one, we have
\begin{equation}\label{characters}
 W_j=\Span\{\chi_M|_X:\rank M\le j\},\qquad
 W_j=k^X\quad(j\ge r).
\end{equation}
Here we use the zero matrix to complete a sum to $j$ terms and the
orthogonality of characters on $G^*$. We take matrix ranks in $G$ over $\F$ and character values in $k$.

\begin{lemma}\label{cubics}
For any $X\subseteq G^*$ the map
\[
 P_3\longrightarrow W_2\otimes_k k^T,\qquad
 F\longmapsto\sum_{a\in T}
       (\partial F/\partial Z_a)(p)\otimes\ee_a
\]
is onto, where $\ee_a$ are the coordinate vectors of $k^T$.
\end{lemma}
\begin{proof}
By restriction it suffices to prove the assertion for $X=G^*$. For $h\in G$
put $T_h=\{a\in T:\rank(h+a)\le2\}$. By \eqref{characters} the
vectors $E_{h,a}=\chi_{h+a}\otimes\ee_a$, $a\in T_h$, as $h$ varies,
form a basis of the target. For $a+b+c=h$ the image of $Z_aZ_bZ_c$
is $E_{h,a}+E_{h,b}+E_{h,c}$, counting repetitions. By duality we
have only to show that a function $f:T_h\to k$ satisfying
\begin{equation}\label{triples}
 f(a)+f(b)+f(c)=0\qquad(a,b,c\in T,\ a+b+c=h)
\end{equation}
is zero. Every $a\in T_h$ occurs in such a triple by rank decomposition
of $h+a$. Thus $T_h$ is empty for $\rank h>3$. If $\rank h\le1$,
use $(h,h,h)$ and $(h,a,a)$. By row and column operations we may
now take $h=\operatorname{diag}(I_j,0)$, $j=2,3$.

\smallskip
\noindent\emph{Case 1.} $j=2$.
Let $U$ be the first coordinate plane and label its three nonzero
vectors by $1,2,3$. First consider the matrices supported on $U$.
For $i\ne l$ let $P_{il}$ be the projection onto the line $i$
along $l$, and let $N_l$ have both kernel and image equal to $l$ in
$U$. These give all nine matrices of rank one on $U$.
For a permutation $(i,l,m)$ of $(1,2,3)$, applying the maps to
$i,l$ gives
\[
 P_{il}+P_{li}=P_{il}+P_{lm}+N_l=N_1+N_2+N_3=I_U .
\]
Write $a_{il}=f(P_{il})$, $n_l=f(N_l)$ and $c=f(0)$. By
\eqref{triples},
\[
 a_{il}+a_{li}=-c,\qquad a_{il}+a_{lm}=-n_l,\qquad
 n_1+n_2+n_3=0.
\]
Interchanging $i,m$ in the second equality and subtracting, we get
$d_{il}+d_{lm}=0$ for $d_{il}=a_{il}-a_{li}$. Cycling gives
$2d_{il}=0$. Hence $a_{il}=-c/2$, $n_l=c$ and $3c=0$.

For $u\phi\in T_h$ write $u$ as a column and $\phi$ as a row. If
$u\notin U$ and $\phi\notin U^*$, then $h+u\phi$ has rank three,
since both the three column factors and the three row factors are
independent. Here $U^*$ is extended by zero on the remaining
coordinates. Since $h\trp=h$, the function $a\mapsto f(a\trp)$
also satisfies \eqref{triples}. It therefore suffices to consider
$u\notin U$ and $0\ne\phi\in U^*$. If $v\in U$ and $\phi(v)=1$, then $h+v\phi$
has rank one on $U$. Applying \eqref{triples} to
$u\phi,(u+v)\phi,h+v\phi$ gives $f((u+v)\phi)=-f(u\phi)$.
The two such $v$ form a basis of $U$. Thus
\[
 f((u+v)\phi)=(-1)^{\phi(v)}c_\phi\quad(v\in U),\qquad c_\phi=f(u\phi).
\]
For a basis $\phi,\psi$ of $U^*$ with dual basis $v_1,v_2$, we have
$(u+v_1)\phi+(u+v_2)\psi+u(\phi+\psi)=h$. Replace $u$ by $u+v$
for all $v\in U$. Equation \eqref{triples} gives a relation among
the three distinct characters of $U$ indexed by $\phi,\psi,\phi+\psi$,
with coefficients $-c_\phi,-c_\psi,c_{\phi+\psi}$. Hence all three vanish.

\smallskip
\noindent\emph{Case 2.} $j=3$.
In a triple summing to $h$, the column factors span the column
space of $h$ and the row factors span its row space. On the first
three coordinates the columns therefore form a basis and the rows
its dual basis. Thus \eqref{triples} gives one equation for each
unordered basis of $\F^3$, with the three coordinate projections
as arguments. The projections are precisely $P=u\phi$ with
$\phi(u)=1$. Each occurs three times, since $\ker\phi$ has three
unordered bases. Summing all the equations gives $\sum_P f(P)=0$.

Fix $P=u\phi$ and sum only over those bases for which the sum of
the coordinates of $u$ and the sum of the dual coordinates of $\phi$
are both one in $\F$. We claim that $P$ occurs three times in this
sum and every other projection once. For $Q=w\psi$ the bases giving
$Q$ are $\{w,v_1,v_2\}$, indexed by $z=v_1+v_2\in W\setminus\{0\}$
with $W=\ker\psi$. Write
\[
 u=aw+u',\qquad \phi=b\psi+\phi',\qquad
 u'\in W,\quad \phi'(w)=0,\quad\phi'(u')=1+ab .
\]
The coordinate sum on $W$ has kernel $\{0,z\}$. Hence we require
$u'\in\{0,z\}$ if $a=1$, $u'\notin\{0,z\}$ if $a=0$, and in either
case $\phi'(z)=1+b$. If $a=1$ and $u'\ne0$, only $z=u'$ works.
If $a=1$ and $u'=0$, then $b=1$ and we have three choices when
$\phi'=0$ (that is, $Q=P$) and one otherwise. If $a=0$, then
$\phi'(u')=1$, so $\phi'$ takes different values on the two nonzero
vectors other than $u'$. This proves the claim. The sum is therefore
$2f(P)+\sum_Q f(Q)=0$, whence $f(P)=0$.
\end{proof}
We next choose $X$ so that $W_{r-1}$ has codimension $\beta$. Let
$\mathcal U$ be the space of upper triangular binary arrays, including
the diagonal, and let $\pi:G\to\mathcal U$ be the natural projection.
Set $d=r(r+1)/2$ and $\ell=2^d$.

\Needspace{9\baselineskip}
\begin{lemma}\label{project}
The singular matrices in $G$ have image $\mathcal U\setminus\{I_r\}$
under $\pi$. For each pair $i=(a,b)$ with $a<b$ in $T$, there are
invertible binary matrices $U_i,V_i$ such that, on putting
\[
  \pi_i(M)=\pi(U_iMV_i\trp),\qquad L_i=\operatorname{im}\pi_i^*\subset G^*,
\]
each nonzero member of $\{a,b\}$ is alone in its fiber under
$\pi_i|_T$, and $\dim_{\F}(L_i+L_j)\le d+8r$ for all $i,j$.
\end{lemma}
\begin{proof}
Every completion of $I_r$ is lower unitriangular. A diagonal array
with a zero on the diagonal has a singular diagonal completion. In
the remaining case choose the last column $v$ containing a one
strictly above the diagonal, say in row $u<v$. To the right of this
column rows $u$ and $v$ are both zero. If the diagonal entry in row
$v$ is zero, complete this row by zeros. Otherwise make it equal to
row $u$. This proves the first assertion.

For the nonzero members $xy\trp$ of the pair choose a linear form
taking the value one on all the $x$'s, and similarly for the $y$'s.
This is possible since two distinct nonzero binary vectors are
independent. Use these forms as the first row of $U_i$ and the last
row of $V_i$, respectively. Starting with the identity, interchange the required row with a
row whose index has nonzero coefficient in the form. Replacing the
new row by the form preserves invertibility.
Thus at most two rows are changed in each matrix.

The transformed rank-one matrices have entry one in position $(1,r)$.
Each is the product of its last column and its first row, both of
which are recorded by $\pi$. This proves the assertion on the fibers.
The coordinates of $\pi_i$ agree with those of $\pi$ except in at
most two rows and two columns. Thus $L_i$ is contained in the sum of
$\operatorname{im}\pi^*$ and a space of dimension at most $4r$, giving
the stated bound.
\end{proof}
\begin{lemma}\label{blocks}
There exist disjoint translates $X_i=\zeta_i+L_i$ such that, for
$X=\bigcup_i X_i$, the annihilator of $W_{r-1}$ in $(k^X)^*$ has
basis $(\lambda_i)_i$ given by
\begin{equation}\label{lambda}
 \lambda_i(\zeta_i+\pi_i^*\eta)=(-1)^{\eta(I_r)}
   \quad(\eta\in\mathcal U^*),\qquad
 \lambda_i(\xi)=0\quad(\xi\notin X_i).
\end{equation}
We identify a function $\lambda$ with the functional
$f\mapsto\sum_{\xi\in X}\lambda(\xi)f(\xi)$.
\end{lemma}
\begin{proof}
For $0\ne u\in\F^r$ put $K_u=\{M:u\trp M=0\}$ and
$H_u=K_u^\perp\subset G^*$, of dimension $r$. Choose the translates
successively so that their images in $G^*/H_u$ are disjoint for
every $u$. For each earlier index $j$ and each $u$ it suffices to
avoid $\zeta_j+L_i+L_j+H_u$ when choosing $\zeta_i$. There are
$\beta<2^{4r}$ indices and fewer than $2^r$ choices of $u$. By
Lemma~\ref{project} the number of excluded points is less than
\[
 2^{4r}2^r2^{d+9r}=2^{d+14r}=2^{976}<2^{1024}=|G^*|.
\]
This is where we use $r=32$.

By \eqref{characters}, $W_{r-1}$ is the sum over $u\ne0$ of the
spans of $\chi_M|_X$ for $M\in K_u$, since every singular matrix has
a nonzero left null vector. For fixed $u$ these characters span the
restrictions of all functions on $G^*/H_u$. Disjointness in that
quotient implies that each such space is closed under multiplication
by the indicator of $X_i$. Hence $W_{r-1}$ is the direct sum of its
restrictions to the $X_i$, extended by zero.

On $X_i$ we have
$\chi_M(\zeta_i+\pi_i^*\eta)=\chi_M(\zeta_i)(-1)^{\eta(\pi_i(M))}$.
Since multiplication on either side by an invertible matrix preserves
rank, Lemma~\ref{project} shows that all characters on $\mathcal U^*$
except the one indexed by $I_r$ occur up to sign for singular $M$.
Orthogonality
now gives \eqref{lambda}.
\end{proof}
In particular $|X|=\ell\beta=s$, $\dim_k W_{r-1}=s-\beta$ and
$W_{r-1}$ contains no coordinate vector of $E$, since at every
point some $\lambda_i$ is nonzero.
\medskip
\begin{proof}[Proof of Theorem~\ref{art}]
For $i=(a,b)$, $a<b$, put
\[
 u_i=\frac1\ell\sum_{\xi\in X_i}p_a(\xi)p(\xi),\qquad
 v_i=\frac1\ell\sum_{\xi\in X_i}p_b(\xi)p(\xi) .
\]
The coordinate of $u_i$ at $c$ is zero unless $\pi_i(c)=\pi_i(a)$,
in which case it is $\chi_{a+c}(\zeta_i)$. A similar formula holds
for $v_i$. Since $b\ne0$, Lemma~\ref{project} gives $v_i=\ee_b$ for every $i$.
If $a\ne0$, then $u_i=\ee_a$. For $a=0$, $u_i$ is $\ee_0$ plus a linear combination of
the $\ee_c$, $c\ne0$. Hence the $p(\xi)$ span $k^T$, so the $p_a$
are linearly independent. Moreover the $u_i\wedge v_i$ form a basis
of $\bigwedge^2 k^T$. Indeed the pairs with $a\ne0$ give the usual
basis on the nonzero indices, and the remaining pairs give
$\ee_0\wedge\ee_b$ modulo this subspace.

For $\xi\in X_i$ define
\[
 q(\xi)=\lambda_i(\xi)\bigl(p_a(\xi)v_i-p_b(\xi)u_i\bigr).
\]
Since $\lambda_i^2=1$ on $X_i$, we get
\begin{equation}\label{skew}
 \sum_{\xi\in X}\lambda_i(\xi)p(\xi) q(\xi)\trp
     =\ell(u_iv_i\trp-v_iu_i\trp).
\end{equation}
The matrices in \eqref{skew} are skew-symmetric. Thus all the
$\lambda_i$ vanish on $p_cq_d+p_dq_c$, which proves \eqref{symmetric}
by Lemma~\ref{blocks}. Pairing $p_cq_d-p_dq_c$ with $\lambda_i$ gives
$2\ell$ times the $(c,d)$-coordinate of $u_i\wedge v_i$ for $c<d$.
Consequently the matrix of \eqref{theta} in these coordinates is
invertible.

Lemma~\ref{cubics} now gives the hypothesis on $D$ in
Proposition~\ref{criterion}. Hence $\Omega_A\to\Omega_{B_r}$ is
injective. Lemma~\ref{dimension} gives $\dim_k\Omega_A=\dim_k A-1+\beta$.
By \eqref{pieces}, $\dim_k\m/\m^2=e$ and $\m^r=0$, whereas
$x_0^{r-1}=t^{r-1}\ne0$ since $p_0=\mathbf1$. All the coefficients
used above are rational.
\end{proof}
Varying the $q_a$ gives a flat family in which the dimension of
the module of differentials is constant while that of the common
kernel changes.
\begin{corollary}\label{family}
Let $C=\gr_\m A$. Then $\Omega_C\simeq\gr_F\Omega_A$ and
\[
 \tau(C)\simeq\bigwedge\nolimits^2 C_1,\qquad \tau(A)=0.
\]
More precisely, for an indeterminate $w$ put
$\mathcal A=k[w][p_at+wq_at^{r-2}:a\in T]\subseteq B_r[w]$.
Both $\mathcal A$ and $\Omega^1_{\mathcal A/k[w]}$ are finite free
over $k[w]$. The fiber at zero is $C$, and every fiber at $w=c\ne0$
has zero common kernel.
\end{corollary}
\begin{proof}
Since $y_a^2=y_b^2$ in $C$, we have
$(y_a+y_b)(y_a-y_b)=0$. Thus
\[
 (y_a+y_b)\,\dd(y_a-y_b)=y_b\,\dd y_a-y_a\,\dd y_b\in\tau(C).
\]
By Lemma~\ref{dimension} these forms for $a<b$ give a basis modulo
$\dd C$. The embedding $C\subseteq B_r$ detects $\dd C$, proving
the formula for $\tau(C)$. The surjection $\Omega_C\to\gr_F\Omega_A$
is an isomorphism by equality of dimensions.

The decomposition \eqref{pieces} holds over $k[w]$. Choose bases of
the $W_j$ in it. The differentials of the resulting nonconstant basis
elements together with the alternating forms give a basis on each
fiber by Lemma~\ref{dimension}, applied over its residue field.
Since differentials commute with base change, these elements generate
by Nakayama's lemma and are independent over $k(w)$, hence over
$k[w]$. On the fiber at $c$ the map in \eqref{theta} is $c\Theta$.
\end{proof}
In particular $A$ admits no standard grading, since otherwise
$A\simeq C$. Also $x_0$ is $t$ times a unit in $B_r$. Hence
\[
 \operatorname{Soc}(A)=A\cap Et^{r-1}=\m^{r-1},\qquad
 \dim_k\operatorname{Soc}(A)=s-\beta>1 .
\]
Thus $A$ is not Gorenstein, and $\m^3 B_r\not\subseteq A$ since
$\m B_r=tB_r$ and $W_{r-1}\ne E$. The latter noncontainment is
necessary by \cite[Corollary 2.12]{CGW}, which gives a nonzero kernel
for a nonprincipal local subalgebra whenever $\m^3 B_r\subseteq A$.
\section{Passage to an integral curve}

For $N\ge r$ let $A_N$ be the inverse image of $A$ under the
reduction $B_N\to B_r$, and let $\m_N=A_N\cap tB_N$.
The next lemma lifts the injectivity in Theorem~\ref{art} from
order $r$ to all higher orders.

\begin{lemma}\label{lift}
For all $N\ge r$ and $j\ge1$ we have
$\m_N^j=A_N\cap t^jB_N$ and $\gr_{\m_N} A_N=C_N$.
Moreover $\Omega_{A_N}\to\Omega_{B_N}$ is injective.
\end{lemma}
\begin{proof}
Set $F^j A_N=A_N\cap t^jB_N$. The ideal $F^1 A_N=\m_N$ is
nilpotent with quotient $k$, so $A_N$ is local. By \eqref{pieces}
and \eqref{characters}, taking initial forms gives
\[
 F^j A_N/F^{j+1} A_N \simeq
 \begin{cases}
   W_jt^j & (0\le j<r),\\
   Et^j=W_jt^j & (r\le j<N).
 \end{cases}
\]
Each degree $i$ component is spanned by initial forms of products
of $i$ lifts of the $x_a$. Given $f\in F^j A_N$, subtract linear
combinations of such products successively in degrees $i=j,\ldots,N-1$.
Every term subtracted lies in $\m_N^i\subseteq\m_N^j$, and
$F^N A_N=0$. Thus $F^j A_N\subseteq\m_N^j$. The reverse inclusion
follows from $\m_N\subseteq tB_N$, and the identifications above
respect multiplication.

The map \eqref{gradient} depends only on the graded pieces in degrees
one and two and the multiplication of degree-one elements. It is
therefore the same for $C_N$ and $C_r$. Every form $a\,\dd b$
over $A$ lifts to $A_N$, and reduction preserves exact forms.
Thus $H(A_N)\to H(A)$ is surjective. By Lemma~\ref{dimension}
both spaces have dimension $\beta$, so this map is an isomorphism.

If $\omega\in\Omega_{A_N}$ maps to zero in $\Omega_{B_N}$, its
reduction in $\Omega_A$ maps to zero in $\Omega_{B_r}$ and hence
vanishes by Theorem~\ref{art}. Thus $[\omega]=0$ in $H(A_N)$,
so $\omega=\dd f$ for some $f\in A_N$. In characteristic zero
the kernel of $\dd:B_N\to\Omega_{B_N}$ is $E$. Hence
$f\in A_N\cap E=k\mathbf1$, whence $\omega=0$.
\end{proof}

\begin{remark}
Let $2\le N<r$ and let $D_N$ be the image of $A$ in $B_N$.
Then $\Omega_{D_N}\to\Omega_{B_N}$ is not injective.
Indeed, write $\mathfrak a$ for the maximal ideal of $D_N$
and $z_a$ for the image of $x_a$ in $D_N$.
The linear independence of the $p_a$ implies that the classes
$\bar z_a$ are linearly independent in $\mathfrak a/\mathfrak a^2$.
For $a<b$ the form $z_a\,\dd z_b-z_b\,\dd z_a$ therefore has
nonzero image $2\bar z_a\wedge\bar z_b$ in $H(D_N/\mathfrak a^2)$
by \eqref{square}. Its image in $\Omega_{B_N}$ vanishes, since
it is a multiple of $t^{r-2}\dd t$ and $r-2\ge N-1$.
\end{remark}

\begin{proof}[Proof of Theorem~\ref{curve}]
Choose distinct $c_\xi\in k$, $\xi\in X$, and put
\[
 S=k[z],\qquad g=\prod_{\xi\in X}(z-c_\xi),\qquad J=gS .
\]
By the Chinese remainder theorem the maps $z\mapsto c_\xi+t$ identify
$S/J^N$ with $B_N$ compatibly in $N$. Put
\[
 R=\{f\in S:f\bmod J^r\in A\},\qquad \n=R\cap J .
\]
Then $R/J^N=A_N$ for $N\ge r$ and $R/\n=k$. Since
$k[g^r]\subseteq R\subseteq S$ and $S$ is finite over $k[g^r]$,
$R$ is a one-dimensional affine domain. Also $J^r\subseteq R$ gives
$R[1/g^r]=S[1/g^r]$, so that $S$ is the normalization of $R$.

\Needspace{7\baselineskip}
We claim that
\begin{equation}\label{powers}
 \n^j=R\cap J^j\quad(j\ge1),\qquad \n^N=J^N\quad(N\ge r).
\end{equation}
Indeed $J^{rj}=g^{r(j-1)}J^r\subseteq\n^j$. Modulo $J^{rj}$ the two
sides of the first equality have images $\m_{rj}^j$ and
$A_{rj}\cap t^jB_{rj}$, which are equal by Lemma~\ref{lift}. The
second equality follows since $J^r\subseteq R$.

Suppose $\omega\in\ker(\Omega_R\to\Omega_S)$. Its reduction in
$\Omega_{A_N}$ vanishes for every $N\ge r$ by Lemma~\ref{lift}.
The conormal sequence and \eqref{powers} give
\[
 \omega\in J^N\Omega_R+R\,\dd(J^N)
      =\n^N\Omega_R+R\,\dd(\n^N)\subseteq\n^{N-1}\Omega_R .
\]
Localizing this inclusion at $\n$ for each $N\ge r$ and applying
Krull's intersection theorem to the finite $R_\n$-module
$(\Omega_R)_\n$, we obtain
\[
  \omega_\n\in\bigcap_{N\ge r}(\n R_\n)^{N-1}(\Omega_R)_\n=0 .
\]
Since $\n^{2r}=J^{2r}\subseteq g^rR\subseteq\n$, the only prime of
$R$ containing $g^r$ is $\n$. On inverting $g^r$ the map on
differentials is an isomorphism, and $R$ is regular away from $\n$.
Thus $\omega=0$. The inclusion $\Omega_R\subseteq S\,\dd z$
proves torsion-freeness.

The conductor contains $J^r$. Any larger $S$-ideal would give a
nonzero ideal of $B_r$ contained in $A$. Such an ideal contains
$\varepsilon_\xi t^{r-1}$ for some coordinate vector
$\varepsilon_\xi\in E$. This contradicts \eqref{pieces} and
Lemma~\ref{blocks}. Thus the conductor is $J^r=\n^r$.

For each $j\ge0$, choose $N\ge r$ with $N>j$. By \eqref{powers},
the degree-$j$ piece of $\gr_\n R$ agrees with that of
$\gr_{\m_N} A_N$. These identifications respect multiplication,
so Lemma~\ref{lift} gives
\begin{equation}\label{tangent}
 \gr_\n R=\bigoplus_{j\ge0}W_jt^j\subseteq E[t].
\end{equation}
Its component of degree one has dimension $e$ and every component of degree
at least $r$ has dimension $s$. This gives the embedding dimension
and the Hilbert--Samuel multiplicity, respectively. Since $e>1$, $\n$ is singular. The map
$Z_a\mapsto p_at$ presents \eqref{tangent} as the coordinate ring of
the union of the lines $kp(\xi)$. They are distinct since $p_0=\mathbf1$
and $W_r=E$ separates the points of $X$.

Finally, each $A_N$ is local, so
$R_\n/\n^N R_\n\simeq R/\n^N=A_N$ for $N\ge r$ by \eqref{powers}.
Taking inverse limits under the compatible reduction maps gives
\[
 \widehat{R_\n}=\varprojlim_{N\ge r} A_N
   =\left\{(f_\xi)\in\prod_{\xi\in X}k[[t]]:
                  (f_\xi\bmod t^r)_\xi\in A\right\}.
\]
This ring is reduced. Each projection is onto. Indeed, the
$\xi$th component of $x_0$ has linear term $t$, so its powers of
orders $0,\ldots,r-1$ form a basis of $k[t]/(t^r)$. All terms of
order at least $r$ may be prescribed independently. The kernels are
incomparable prime ideals, as is seen by using the elements
$\varepsilon_\xi t^r$. Their product is zero, so they are exactly
the minimal primes. Each quotient is $k[[t]]$, as required.
\end{proof}

\end{document}